\documentclass[11pt]{amsart}
\usepackage{amsmath,amssymb,mathtools}
\usepackage[hidelinks]{hyperref}
\usepackage[margin=1.15in]{geometry}
\hypersetup{pdftitle={Centralizers in locally finite simple groups and coverings by finite simple subgroups},pdfauthor={Ivan Samuil Nnuga Mongo}}
\newtheorem{theorem}{Theorem}[section]
\newtheorem{lemma}[theorem]{Lemma}
\newtheorem{proposition}[theorem]{Proposition}
\newtheorem{corollary}[theorem]{Corollary}
\theoremstyle{remark}
\DeclareMathOperator{\Alt}{Alt}
\DeclareMathOperator{\PSL}{PSL}

\DeclareMathOperator{\dl}{dl}
\DeclareMathOperator{\rk}{rk}
\DeclareMathOperator{\GL}{GL}
\DeclareMathOperator{\Stab}{Stab}
\newcommand{\F}{\mathbb F}
\newcommand{\gen}[1]{\langle #1\rangle}
\newcommand{\modelfamily}{\mathcal E}
\title[Centralizers and conjugacy coverings]{Centralizers in locally finite simple groups and coverings by finite simple subgroups}
\author{Ivan Samuil Nnuga Mongo}
\date{December 2026}
\subjclass[2020]{Primary 20F50, 20E32; Secondary 20C20, 20F65, 20F67.}
\keywords{Locally finite simple groups, centralizers, Kegel covers, modular representations, conjugacy coverings, periodic groups, HNN extensions.}
\begin{document}
\begin{abstract}
We prove that every nonlinear simple locally finite group has a nonidentity element whose
centralizer is not virtually soluble. We also construct, for infinitely many primes $q$, a countably
infinite simple group that is the union of the conjugates of a proper subgroup isomorphic to
$\PSL_2(q)$. These results give a negative answer to Problem 18.53 and a positive answer to Problem
18.54 of the Kourovka Notebook. The first proof uses a norm argument for modules in characteristic
two to produce sections of unbounded derived length in a fixed centralizer. The second uses periodic
quotients of HNN extensions; two conditions on chains of conjugate elements allow the filling
exponent to remain fixed throughout the construction.
\end{abstract}
\maketitle

\section{Introduction}
A centralizer can reveal substantial information about a locally finite group, even when the group
itself is simple. There is, however, an important distinction between a centralizer that is locally
soluble up to finite index and one that is soluble up to finite index. Meierfrankenfeld
\cite{meiercentral} constructed a nonlinear simple locally finite group in which every nonidentity
element has a centralizer of the former kind. The question of whether every centralizer can be of
the latter kind goes back to Hartley and appears as Problem 18.53 of the Kourovka Notebook,
attributed there to M.~Kuzucuoglu \cite{kourovka}.

The second question concerns groups in which every element is conjugate to an element of a fixed
finite subgroup. Cutolo, Smith and Wiegold \cite[Theorems~2 and~3]{cutolo} showed that such a
subgroup must be the whole group if the ambient group is locally finite, or if the subgroup is
isomorphic to $A_5$. They raised the possibility that the latter conclusion might hold for every
finite nonabelian simple subgroup. Jabara \cite{jabara} extended the obstruction to $\PSL_2(2^a)$
for positive integers $a$. Problem 18.54 asks whether a proper finite nonabelian simple subgroup can
cover a group by its conjugates. We construct examples in odd characteristic.

The two arguments are independent. In Sections~\ref{sec:first}--\ref{struct}, we first establish two
obstructions to virtual solubility. We then develop a module argument that realizes one of these
obstructions inside a fixed involution centralizer, and apply the structural theory of locally
finite simple groups. In Sections~\ref{sec:second}--\ref{sec:restart}, we reduce the covering
problem to a uniform periodic extension lemma. The main work is to check the hypotheses of Coulon's
filling theorem and to ensure that the conditions needed for the next HNN extension survive each
filling.

A group is \emph{linear} if it admits a faithful finite-dimensional representation over a field;
otherwise it is \emph{nonlinear}. A group is \emph{finitary linear} if it admits a faithful linear
action on a vector space (not necessarily finite-dimensional) in which every element $g$ has
$\rk(g-1)<\infty$. We use \emph{virtually soluble} for a group with a soluble subgroup of finite
index. The derived length of a soluble group $S$ is denoted by $\dl(S)$, with $\dl(1)=0$. We write $C_j$ for a
cyclic group of order $j$ and $A_j$ for an alternating group of degree $j$.

\section{Centralizers: the reduction}\label{sec:first}
We begin with the first result.
\begin{theorem}[Problem 18.53]\label{main}
Every nonlinear simple locally finite group has a nonidentity element whose centralizer is not virtually soluble.
\end{theorem}

There are two ways to establish the required failure of virtual solubility. A single centralizer may
contain finite simple sections of arbitrarily large order, or it may contain finite $2$-subgroups of
arbitrarily large derived length. The following elementary observation explains why either is
sufficient. A section of a group is a quotient of one of its subgroups.

\begin{lemma}\label{bounds}
Let $C$ have a soluble normal subgroup $S$ of finite index $m$. Every nonabelian finite simple
section of $C$ has order at most $m$. Every finite $2$-subgroup $P\le C$ satisfies
\[\dl(P)\le \dl(S)+\lfloor\log_2 m\rfloor.\]
\end{lemma}
\begin{proof}
Let $A/B$ be a nonabelian finite simple section of $C$. The image of $A\cap S$ in $A/B$ is soluble
and normal, so it is trivial. Consequently $A/B$ is a quotient of $A/(A\cap S)$, which embeds in
$C/S$. This proves the bound on its order.

For a finite $2$-subgroup $P$, the quotient $P/(P\cap S)$ has order at most $m$. Each nontrivial
step in its derived series decreases the order by a factor of at least two. The extension inequality
for derived length therefore gives
\[
  \dl(P)\leq \dl(P\cap S)+\dl(P/(P\cap S))
  \leq \dl(S)+\lfloor\log_2 m\rfloor.
\]
Taking the core of a soluble subgroup of finite index supplies the normal subgroup required in the lemma.
\end{proof}

\section{Norms on modules in characteristic two}\label{modules}
The alternating-cover argument will require a vector that generates a regular module for a finite
$2$-group and satisfies a compatibility condition with a bilinear form. We first obtain such a
vector for alternating groups and then pass to extensions with an odd-order kernel.

Throughout this section, let $k$ be an algebraic closure of $\F_2$. For a finite group $T$, write
$N_T=\sum_{t\in T}t$ for the norm element of its group algebra. An orbit is regular if its point
stabilizers are trivial. A nontrivial module means one on which the group acts nontrivially.

\begin{lemma}\label{weights}
Suppose that $T$ is a finite $2$-subgroup of $A_n$ with at least seven regular orbits on the natural
set. If $V$ is a nontrivial $kA_n$-module (its action is not trivial), $x\in T$ has order two, and
$b$ is an invariant bilinear form with values in a trivial module, there exists $v\in V$ with
$N_Tv\ne0$ and $b(v,xv)=0$.
\end{lemma}
\begin{proof}
Choose six regular orbits and arrange them in two triples. Identify each orbit with the regular
$T$-set. For each triple and each element of $T$, take the $3$-cycle on the three points with that
label. These disjoint cycles generate a subgroup $B\cong C_3^{2|T|}$; the induced action of $T$ on
its cyclic factors is the union of two regular actions. The unused seventh orbit has at least two
letters because $T$ contains an involution. A transposition of two unused letters corrects the
parity of any permutation of the cyclic factors, or any inversion of individual factors. All these
operations are thus realized by elements of the normalizer of $B$ in $A_n$.

Maschke's theorem decomposes $V$ into weight spaces $V_\chi$ for $B$. The subgroup $B$ normally
generates $A_n$, so a nontrivial weight occurs. Identify the characters of $B$ with vectors in
$\F_3^{2|T|}$. We seek a weight whose $T$-stabilizer is trivial and whose inverse is not a
$T$-translate.

If a weight has at least three nonzero coordinates, invert individual coordinates so that precisely
one equals $1$ and the others equal $-1$. The unique positive coordinate forces the stabilizer to be
trivial, while the unequal sign counts rule out an inverse translate. If the weight has two nonzero
coordinates, move one into each regular copy and make both positive. If it has just one, make it
positive. These choices have the same two properties. The normalizer operations described above
ensure that the chosen weight still occurs in $V$.

Take a nonzero vector $v\in V_\chi$. The summands of $N_Tv$ belong to distinct weight spaces, so
their sum is nonzero. Invariance of the form gives $b(V_\chi,V_\psi)=0$ unless $\chi\psi=1$. In
particular, $b(v,xv)=0$, as required.
\end{proof}
\begin{corollary}\label{perm}
Let $T$ be a nontrivial $2$-subgroup of $A_n$ having at least seven regular orbits on the natural
set. Every nontrivial permutation action of $A_n$ has a regular $T$-orbit.
\end{corollary}
\begin{proof}
Apply Lemma~\ref{weights} to the permutation module with the zero form, using any involution of $T$.
On a basis vector the norm is the orbit sum multiplied by the order of its stabilizer. Since the
characteristic is two, it is nonzero only when that stabilizer is trivial.
\end{proof}

\begin{lemma}[Rank estimate]\label{rank}
For each nonnegative integer $a$ there is an integer $s(a)$ with the following property. Let $K$ be
a finite group with a normal subgroup $D$ such that $K/D\cong A_n$. Suppose a $2$-subgroup $T$ of
$K$ maps injectively to $A_n$ and has at least $s(a)$ regular orbits in the natural action. If
$\rho$ is a finite-dimensional representation of $K$ over any field and $\ker\rho\le D$, then
\[
  \rk(\rho(t)-1)>a \qquad (t\in T\setminus\{1\}).
\]
\end{lemma}
\begin{proof}
Fix a nonidentity element $t$ of $T$. Choose $s$ points, one from each of $s$ distinct regular
orbits. Their set $I$ is disjoint from $tI$. We will choose $s=s(a)$ at the end of the proof. Lift
two generators of $A_I$ to $K$. Their commutators with $t$ project to permutations supported in
$I\cup tI$; restriction to $I$ maps the subgroup generated by these commutators onto $A_I$. If
$\rk(\rho(t)-1)\le a$, each commutator differs from the identity by rank at most $2a$, by
subadditivity of rank. The sum $L$ of their two displacement spaces is invariant under both matrices
and has dimension at most $4a$. Their generated matrix group acts trivially on the quotient by $L$.
The kernel of restriction to $L$ is abelian (its elements are maps of the form $1+f$ with image of
$f$ in $L$ and $f|_L=0$). As $\ker\rho\le D$, the matrix group has a quotient $A_s$, and this
quotient kills the abelian normal kernel. Thus a finite subgroup of $\GL(L)$ has a quotient $A_s$.

Choose distinct odd primes $p_1,p_2>\max(4a,2)$ and set
\[
  s(a)=\max\{5,(4a+1)p_1,(4a+1)p_2\}.
\]
At least one of these primes, say $\ell$, differs from the characteristic of the field. Over an algebraic closure, every irreducible representation of a finite
$\ell$-group in cross-characteristic has degree a power of $\ell$. Consequently every finite
$\ell$-subgroup of $\GL_{4a}$ is abelian and has elementary abelian rank at most $4a$. But $A_s$
contains an elementary abelian $\ell$-subgroup of rank $\lfloor s/\ell\rfloor$, which lifts as a
quotient of a finite $\ell$-subgroup by Sylow's theorem. The choice of $s=s(a)$ gives
$\lfloor s/\ell\rfloor\ge 4a+1$, a contradiction. The choice is independent of the field.
\end{proof}

\begin{lemma}[Odd-order kernels]\label{dual}
An odd-order finite group has no nontrivial self-dual irreducible $k$-module.
\end{lemma}
\begin{proof}
Inversion induces a linear involution on the center of the semisimple algebra $kD$. On the basis of
class sums it fixes only the identity class: an odd-order inner automorphism cannot induce
nontrivial inversion on a nontrivial odd-order cyclic subgroup. On the basis of primitive central
idempotents it permutes the irreducible types by duality. For a basis permuted by an involution, the
rank of the involution minus the identity equals the number of two-element orbits, also in
characteristic two. The two bases therefore have the same number of fixed elements. The trivial type
is the unique fixed type.
\end{proof}

\begin{lemma}[Modular norm lemma]\label{module}
For a finite $2$-group $T$ there is an integer $r(T)$ with the following property. Let $K$ be a
finite perfect group with $D\lhd K$ of odd order and $K/D=A_n$. Suppose that $T\le K$ and its image
has at least $r(T)$ regular orbits with $T$ acting faithfully. Let $x\in T$ be an involution. If $V$
is a finite-dimensional nontrivial $kK$-module and $b$ an invariant bilinear form with values in a
trivial module, there exists $v\in V$ such that
\begin{equation}\label{norm}N_Tv\ne0,\qquad b(v,xv)=0.\end{equation}
\end{lemma}
\begin{proof}
Choose a nontrivial irreducible composition factor $W$ of $V$. Such a factor exists: if all
composition factors were trivial, the image of $K$ would be contained in a unitriangular group and
would be soluble; perfectness would make it trivial. The odd-order theorem \cite{feitthompson} gives
the solubility of $D$. The kernel of the action on $W$ is contained in $D$, since otherwise its
image in the simple quotient $K/D$ would be the whole quotient and the image of $K$ on $W$ would
again be soluble.

Set $a=2|T|^2$ and take $r(T)=\max\{8,s(a)\}$, using Lemma~\ref{rank}. This choice also ensures the
seven regular orbits needed in Lemma~\ref{weights}, and $n\ge8$. We distinguish three cases
according to the restriction of $W$ to normal subgroups of $K$ contained in $D$.

\smallskip\noindent\textit{Case 1: $D$ acts trivially on $W$.}

Apply Lemma~\ref{weights} to $W$ with the zero form. Take a nonzero vector in the selected
$B$-weight space and lift to the corresponding weight space in $V^D$ of the submodule mapping onto
$W$. Exactness of fixed points for $D$, and of weight spaces for $B$, gives the lift. The norm is
nonzero in $W$ and hence in $V$, while the distinct inverse-weight condition gives orthogonality for
$b$.

\smallskip\noindent\textit{Case 2: Some normal subgroup $B_0$ of $K$ contained in $D$ acts nonhomogeneously on $W$.}

Here nonhomogeneous means that the restriction contains more than one irreducible isomorphism type.
By Clifford theory $K$ acts transitively on its distinct irreducible $B_0$-types $\Xi$. All these
types are nontrivial. If $D$ has more than one orbit on $\Xi$, $A_n$ acts nontrivially on the set of
orbits. If duality preserves $\Xi$, it pairs the $D$-orbits without fixed points: each orbit has odd
size and by Lemma~\ref{dual} no type is self-dual. The action on pairs remains nontrivial, since
otherwise the transitive perfect image would be a $2$-group. Corollary~\ref{perm} yields a regular
$T$-orbit on the pairs, or on the orbits themselves if duality does not preserve $\Xi$. Any type in
one of these orbits has trivial $T$-stabilizer and is not sent to its dual by $x$.

If $D$ is transitive on $\Xi$, choose a nontrivial primitive quotient action (a maximal proper
system of blocks, allowing singleton blocks). The image of $D$ is soluble and transitive, so a
minimal nontrivial normal subgroup inside it is elementary abelian and regular; denote it by $A$.
Indeed a nontrivial normal subgroup in a faithful primitive action is transitive, and a transitive
abelian group is regular. Its centralizer in the permutation group equals $A$. The image of $K$ is
nontrivial perfect and hence nonsoluble, so the kernel of its conjugation action on $A$ lies in $D$.
The block set has odd cardinality, and $T$ fixes a block. Identifying that block with the origin of
$A$, $T$ acts linearly. Let $\ell$ be the prime for which $A$ is an elementary abelian $\ell$-group.
Lemma~\ref{rank} gives $|C_A(t)|\leq |A|\ell^{-a-1}$ for every nonidentity element $t$ of $T$. Hence
\[
  \sum_{t\in T\setminus\{1\}}|C_A(t)|
  \leq (|T|-1)\ell^{-a-1}|A|<|A|.
\] There is a regular orbit on the blocks and consequently on $\Xi$. Since the single $D$-orbit has odd size, it is disjoint from its dual by Lemma~\ref{dual}.

In either case lift a nonzero vector of the selected type from $W$ to the corresponding isotypic
component of a submodule of $V$ surjecting onto $W$; this is possible by Maschke's theorem for
$B_0$. The norm is nonzero in $W$ by distinctness of the types, and the invariant pairing with the
$x$-translate vanishes.

\smallskip\noindent\textit{Case 3: Every normal subgroup of $K$ contained in $D$ acts homogeneously on $W$.}

In this case we use the structure of the Fitting group of the odd-order kernel to find tensor
factors on which the elements of $T$ act independently. Pass to the faithful image $K_0$ on $W$, and
write $D_0$ for the image of $D$. Every abelian normal subgroup of $K_0$ lying in $D_0$ acts by
scalars, hence is cyclic. If $Q$ is a Sylow subgroup of the Fitting group $F(D_0)$, its
characteristic abelian subgroups are therefore cyclic. The odd-prime case of P. Hall's theorem on
groups of symplectic type implies that $Q$ is cyclic or a central product of a cyclic group and an
extraspecial group (see \cite{halltype} and \cite[Fact~1.22]{cherlin}). In the noncyclic case write $Q=E C$ as a central product,
with $E$ extraspecial of exponent $\ell$ and $C$ cyclic, where $E\cap C=Z(E)$ has order $\ell$. The
exponent-$\ell$ choice is the odd-prime form of Hall's theorem. For $e\in E,c\in C$ we have
$(ec)^\ell=c^\ell$; thus $(ec)^\ell=1$ implies $c\in Z(E)$ and $ec\in E$. Conversely each element of
$E$ has order dividing $\ell$. It follows that $E=\{u\in Q:u^\ell=1\}$ is characteristic in $Q$ and
normal in $K_0$.

If $K_0$ acts trivially on all $Q/Z(Q)$, it centralizes $F(D_0)$: the action on $Z(Q)$ is already
trivial and the automorphisms inducing the identity on both these factors form an $\ell$-group.
Perfectness excludes a nontrivial image. Self-centralization of the Fitting group in the soluble
group $D_0$ then gives $D_0=F(D_0)\le Z(K_0)$. The Schur multiplier of $A_n$ for $n\ge8$ is of order
two, so this perfect odd central extension is trivial. We return to Case~1.

Otherwise some $Q$ has a nontrivial action on the symplectic space $S=Q/Z(Q)$ over $\F_\ell$. Its
kernel in $K$ lies in $D$ by perfectness and solubility of $D$. By Maschke's theorem the $T$-action
on $S$ is semisimple. Choose a simple summand $L$. The radical of the restricted form is invariant,
so $L$ is nondegenerate or totally isotropic. In the latter case, the surjection $S\to L^*$ induced
by the form has a $T$-equivariant section with simple image $L'$; the intersection $L\cap L'$ is
zero. The pairing between $L$ and $L'$ is perfect, so $L+L'$ is nondegenerate (a vector orthogonal
to $L$ first has zero $L'$ component, and orthogonality to $L'$ then kills its $L$ component). Each
simple module has dimension at most $|T|$ as a quotient of the regular module. Passing to the
invariant orthogonal complement and iterating produces summands $S_i$ of dimension at most $2|T|$.
This uses the alternating commutator form. Lemma~\ref{rank} ensures that each $1\ne t\in T$ acts
nontrivially on at least $|T|-1$ of these summands.

The characteristic extraspecial subgroup is the central product of the preimages of $S_i$ in that subgroup.

The nontrivial scalar character $\chi$ of the common center determines a unique irreducible
representation of each extraspecial factor $E_i$. Indeed, let $e_\chi$ be the central character
idempotent in $kE_i$. The vectors $u e_\chi$, indexed by representatives of $E_i/Z(E_i)$, form a
basis of $kE_i e_\chi$. If $u$ is noncentral, some conjugation multiplies that basis vector by a
nontrivial value of $\chi$ on a commutator. Hence the center of this semisimple block is exactly $k
e_\chi$. Over the algebraically closed field it is a single full matrix algebra, proving uniqueness.
Moreover the simple representation is faithful: a nontrivial normal subgroup of an extraspecial
group intersects its center nontrivially, and $\chi$ is faithful on that center. It follows that
\[W\simeq W_1\otimes\cdots\otimes W_j\otimes M\]
as a module for the extraspecial subgroup, where $M$ is the multiplicity space. For each $i$ let
$\mathcal A_i\subseteq\operatorname{End}(W)$ be the algebra generated by the image of $E_i$; it is
$\operatorname{End}(W_i)$ on the $i$th tensor coordinate and the identity on the others. Since $t\in
T$ normalizes $E_i$, conjugation by $\rho(t)$ preserves $\mathcal A_i$. By the innerness of
automorphisms of a full matrix algebra, it is implemented on this factor by some
$A_i(t)\in\GL(W_i)$. Thus $(\bigotimes_i A_i(t)^{-1}\otimes 1)\rho(t)$ commutes with every $\mathcal
A_i$, and hence is $1\otimes A_M(t)$ by the centralizer of the full tensor matrix algebra. This
proves the required tensor factorization of $\rho(t)$; the individual implementers need not form
linear representations of $T$.

If $A_i(t)$ were scalar, $t$ would centralize the image of $E_i$ and, by faithfulness, act trivially
on $E_i$, hence on $S_i$.

Assign a distinct factor $i(t)$ to each nonidentity element $t$ of $T$ on which its implementer is
nonscalar. This can be done successively, because each element has at least $|T|-1$ available
factors. A nonscalar linear operator has a vector that is linearly independent of its image. On the
factor assigned to $t$, choose such a vector $w_i$ and a linear functional $\lambda_i$ satisfying
\[
  \lambda_i(w_i)=1,\qquad \lambda_i(A_i(t)w_i)=0.
\] On all remaining factors, including $M$, take arbitrary vectors and functionals whose pairing is one. On their tensor product $w$, the product functional takes value one on $w$ and zero on every $tw$, $t\ne1$. It follows that $N_Tw\ne0$.

The inverse image of $Z(Q)$ in $D$ acts on $W$ by a nontrivial $K$-invariant scalar character $\chi$
of odd order (it contains the center of the extraspecial subgroup). Lift $w$ into its
$\chi$-isotypic component in a submodule of $V$ surjecting onto $W$, again by Maschke. The norm
survives the projection, and $\chi^2\ne1$ forces $b(v,xv)=0$. This gives \eqref{norm}.
\end{proof}
\section{Lifting the norm to a centralizer}
The norm lemma gives a vector over an algebraically closed field. To obtain a group-theoretic
section we must descend to $\F_2$ and lift a vector fixed by an involution to an actual element of
its centralizer. The condition on the bilinear form is what makes this possible.
\begin{lemma}\label{lifting}
Let $U$ be a finite $2$-group, with $Z\le Z(U)$ and $V=U/Z$ elementary abelian. Let
$T=P\times\gen{x}$ act on $U$ preserving $Z$, where $x$ has order two. Suppose the commutator
pairing $b:V\times V\to Z[2]$ has image fixed pointwise by $x$. If there is a vector $v$ in
$k\otimes_{\F_2} V$ with $N_Tv\ne0$ and $b(v,xv)=0$ after scalar extension, then the image of
$C_U(x)$ in $V$ contains a regular $\F_2 P$-submodule.
\end{lemma}
\begin{proof}
The commutator pairing is well defined and alternating because $Z$ is central and $U/Z$ is
elementary abelian. Since $x$ fixes its image, $b(v,xw)=b(w,xv)$. Thus $f(v)=b(v,xv)$ is linear over
$\F_2$. In characteristic two the scalar-extended diagonal expression equals the coordinatewise
square of the scalar extension of $f$ in an $\F_2$-basis of its target. Hence its zero set is
$k\otimes\ker f$. Nonvanishing of $N_T$ there implies nonvanishing on $\ker f$ itself. Choose
$v_0\in\ker f$ with $N_Tv_0\ne0$ and lift it to $u\in U$. Then $[u,u^x]=1$, so $uu^x\in C_U(x)$ has
image $w=(1+x)v_0$. We have $N_Pw=N_Tv_0\ne0$. The map $\F_2[P]\to V$, $a\mapsto aw$, is injective:
any nonzero left ideal in the regular module of a finite $2$-group contains its one-dimensional
socle spanned by $N_P$. Its image is therefore the desired submodule.
\end{proof}

\begin{lemma}\label{wreath}
For a finite $2$-group $P$, $\dl(C_2\wr P)=\dl(P)+1$ for the regular wreath product.
\end{lemma}
\begin{proof}
Write $d=\dl(P)$. The upper bound follows from the abelian base. If $d=0$, then $P=1$ and the wreath
product is $C_2$, of derived length one. Choose $p_i\in P^{(i)}\setminus P^{(i+1)}$ for $0\le i<d$.
The iterated commutator of a basis vector of the regular base with $p_0,\ldots,p_{d-1}$ belongs to
the $d$th derived subgroup and corresponds to the product of the difference operators. Expanding it
yields $2^d$ distinct basis vectors: two different ordered subproducts first differ modulo
$P^{(i+1)}$ after cancelling their common factors of smaller index. Their sum is nonzero in the
regular module. Thus the $d$th derived subgroup is nontrivial, which gives the lower bound $d+1$.
\end{proof}

\section{The alternating-cover argument}\label{alternating}
We now use the norm lemma to construct sections of unbounded derived length inside a single
centralizer. The following proposition isolates the precise property of the finite alternating
quotients that the construction needs.
Recall that a Kegel cover of $G$ is a family of pairs $(H,N)$, where $H$ is a finite subgroup of $G$ and $N$ is maximal normal in $H$, such that each finite subgroup of $G$ is contained in some $H$ and intersects its $N$ trivially. We call the cover alternating if its simple quotients are alternating groups.

\begin{proposition}\label{regularcover}
Assume that $G$ is simple locally finite and admits alternating Kegel covers with the following
property: for each finite $T\le G$ and each $r$ there is a finite pair $(H,N)$ with $T\le H$, $T\cap
N=1$, $H/N=A_n$, and at least $r$ regular $T$-orbits on the natural set. Every involution in $G$ has
a centralizer that is not virtually soluble.
\end{proposition}
\begin{proof}
Fix an involution $x$ and suppose its centralizer is virtually soluble. Let $P$ be any finite
$2$-subgroup of $C_G(x)$ with $P\cap\gen{x}=1$. Put $T=P\times\gen{x}$. Choose a pair as in the
hypothesis with enough regular orbits for Lemma~\ref{module}, and also enough that permutations of
the $2$-cycles of the image of $x$ contain an alternating subgroup larger than the bound in
Lemma~\ref{bounds}.

The odd number of Sylow $2$-subgroups of $N$ guarantees one, $Q$, normalized by $T$. Put $J=N_H(Q)$
and $R=J^{(\infty)}$, the terminal derived subgroup. The Frattini argument gives $H=NJ$, and $J/Q$
is an odd-order extension of $A_n$ (that is, the kernel of its map to $A_n$ has odd order). In
particular $K=RQ/Q$ is perfect with odd kernel over $A_n$.

The quotient $J/RQ$ is odd: $R$ maps onto $A_n$ and $(J\cap N)/Q$ is odd. It follows that $T\le RQ$,
and $T$ embeds in $K$.

Use the characteristic upper elementary central series of $Q$, given by $Q_{i+1}/Q_i=\Omega_1
Z(Q/Q_i)$, and intersect it with $R$. Each factor is elementary abelian and $Q$ acts trivially on
it. If $R$ acts trivially on every factor of $Q\cap R$, then it centralizes $Q\cap R$. Here the
automorphisms of a finite $2$-group acting trivially on an elementary abelian normal series form a
$2$-group, and $R$ is perfect.

Let $A_s$ be the large alternating subgroup of the quotient centralizer of $xN$. Schur--Zassenhaus
lifts this centralizer through the odd kernel in $J/Q$: the two involution complements over the same
quotient element are conjugate by the kernel. Let $L\le C_{J/Q}(xQ)$ be the preimage in the lifted
centralizer of the chosen $A_s$. The terminal derived subgroup $L^{(\infty)}$ maps onto $A_s$, since
$A_s$ is perfect. It lies in $K=RQ/Q$, because $(J/Q)/K$ is soluble (in fact of odd order).

Take its preimage in $R$; this still maps onto $A_s$. Commutation with $x$ then gives a homomorphism
into $Q\cap R$, which is central in $R$. Its derived subgroup centralizes $x$ and still maps onto
$A_s$. This contradicts Lemma~\ref{bounds}.

Otherwise take the first factor $U/Z$ on which $R$ acts nontrivially. On $Z$ it acts trivially by
the same automorphism-series argument. All groups here lie in $Q\cap R$, and $U,Z$ are normalized by
$J$.

Replace $U$ by $U_0=[U,R]$ and $Z$ by $Z_0=U_0\cap Z$. The conjugation map
$UR\to\operatorname{Aut}(Z)$ kills $R$ and therefore $[U,R]$. It follows that $Z_0\le Z(U_0)$.

Moreover $V_0=U_0/Z_0=[U/Z,R]$ is nontrivial as an $R$-module: otherwise $R$ acts trivially on the
two successive factors of $0\le V_0\le U/Z$, so its image is abelian and thus trivial.

The commutator pairing on $V_0$ has values in $Z_0[2]$. Its image is fixed by $R$ because $R$
centralizes $Z$, and by $Q$ because $Q$ acts trivially on $V_0$ and the commutator is equivariant.
Thus it is a $K$-invariant pairing with trivial target, and $x\in RQ$ fixes the image.

Apply Lemma~\ref{module} to the scalar extension of $V_0$ and Lemma~\ref{lifting} to its result. The
preimage of the regular $P$-submodule in $C_{U_0}(x)$ is normalized by $P$. Since $P\cap N=1$, its
product with $P$ is a finite $2$-group $P^+$ in $C_G(x)$ with quotient $C_2\wr P$. Since $T\cap
N=1$, it also satisfies $P^+\cap\gen{x}=1$.

Start with $P=1$. At each step the new subgroup $P^+$ is disjoint from $\gen{x}$, so it can serve as
the next $P$ without changing the involution $x$. Repeat the construction. Lemma~\ref{wreath} gives
finite $2$-subgroups of $C_G(x)$ of arbitrarily large derived length. This is impossible by
Lemma~\ref{bounds}.
\end{proof}

\section{Structural cases and the conclusion}\label{struct}
\begin{proof}[Proof of Theorem~\ref{main}]
We now apply the structural theory of simple locally finite groups. The classification in \cite[Theorem~1.5]{delcroix}
separates the finitary, $1$-type, $p$-type and infinity-type cases. The proof uses the cover
hypotheses in each case, rather than a general assertion that centralizers lift through arbitrary
finite kernels.

\paragraph{Infinity type.} Theorems~1.2 and~1.4 of \cite{delcroix} give regular alternating type. For a fixed finite $T$ and $r$, if the pairs with at least $r$ regular orbits could not be chosen cofinally, the complementary pairs with bounded regular-orbit count would give a Kegel cover, contradicting Theorem 1.2. In more detail, the union of two families is a Kegel cover only if one family is a cover: otherwise take the finite subgroup generated by finite witnesses for both failures. The same argument applies after requiring $T$ to embed. Thus Proposition~\ref{regularcover} applies. An involution exists because an alternating factor has even order, so its finite cover stage has even order.

\paragraph{Finitary case.} Hall's classification \cite[Theorem~1.1]{hall} reduces the nonlinear case to infinite alternating and finitary classical groups over locally finite fields. In an alternating group choose a fixed $3$-cycle and permute arbitrarily many unused letters. In the finitary special linear case, use the paired-space description $\operatorname{FSL}_k(V,W,\beta)$ with nondegenerate pairing $\beta$. Choose biorthogonal systems $v_1,v_2,\ldots$ in $V$ and $w_1,w_2,\ldots$ in $W$, with $\beta(v_i,w_j)=\delta_{ij}$. They can be constructed inductively: the annihilators of a finite dual pair are again nondegenerately paired, and each new pair can be chosen there and normalized. Every permutation of finitely many matched pairs acts on their finite-dimensional spans and fixes the complementary annihilators; even permutations induce determinant-one finitary transformations. Take the $3$-cycle on the first three pairs. Even permutations on any finite collection of remaining pairs centralize it, giving alternating subgroups of arbitrarily large degree.

In a finitary classical group with form choose infinitely many mutually orthogonal isometric
hyperbolic planes. Such planes can be selected inductively in the orthogonal complement of a finite
nondegenerate sum: a sufficiently large finite-dimensional nondegenerate subspace is defined over a
finite subfield (stable under the involution in the unitary case), and the finite-field
anisotropic-dimension bound gives a hyperbolic plane there. In the unitary case enlarge the finite
subfield to make the nontrivial involution nontrivial on it.

Choose as $x$ the cyclic permutation of three planes, acting identically on their orthogonal
complement. Even permutations of any finite collection of remaining planes give a copy of $A_s$ in
its centralizer. These transformations are finitary isometries; their perfect alternating subgroup
lies in the derived orthogonal group when that is required, and the even permutations have
determinant one in the unitary case. The $3$-cycle itself lies in such an alternating subgroup on at
least five planes. Thus the relevant centralizer contains simple subgroups of unbounded orders.

\paragraph{$p$-type.} Theorems A and~3.3 of \cite{meiernon} provide projective special linear factors in one characteristic $p$, with the finite stages modulo their normal $p$-subgroups central products of quasisimple groups. Take a fixed element $x$ of prime order $\ell\ne p$ (one may take $\ell=2$ if $p$ is odd, and $\ell=3$ if $p=2$, using a sufficiently large projective special linear factor and Cauchy's theorem). On the cofinal cover just specified, containing $\gen{x}$ faithfully in the quotient, the natural degree of the projective image of $x$ is unbounded by \cite[Lemma~3.1]{meiernon}.

Write $\widetilde H=H/O_p(H)$, with its central product of quasisimple components, and let $L$ be
the component mapping onto the specified projective special linear factor. Such a component exists
since the commuting images of the components are normal in the simple quotient. Its kernel is
central, and the other components centralize $L$. The image $\widetilde x$ acts on $L$ by
conjugation by its component in $L$, since the components commute.

A matrix representative $X$ of the projective image of $x$ has $X^\ell$ scalar. Its minimal
polynomial divides a separable polynomial of degree $\ell$, so there are at most $\ell$ irreducible
factors, each of degree at most $\ell$. In natural dimension $d$, some primary component therefore
has multiplicity at least $d/\ell^2$. The even permutations of these equal irreducible summands are
determinant-one matrices commuting with $X$; their images in the projective group form a copy of
$A_s$ (a nonidentity permutation of summands is not scalar).

For the preimage $B\le L$ of this $A_s$, $[B,\widetilde x]\le Z(L)$, which $\widetilde x$
centralizes. The map $b\mapsto[b,\widetilde x]$ on $B$ is a homomorphism into an abelian group, so
$B'\le C_{\widetilde H}(\widetilde x)$ and still maps onto $A_s$.

Finally, if $yO_p(H)$ centralizes $\widetilde x$, then $\gen{x^y}$ and $\gen{x}$ are complements in
$O_p(H)\gen{x}$. Schur--Zassenhaus conjugates them by $O_p(H)$, and their elements projecting to
$\widetilde x$ coincide. Thus the centralizer in $H$ surjects onto the quotient centralizer. This
gives sections $A_s$ of unbounded order in $C_G(x)$, contradicting Lemma~\ref{bounds}.

\paragraph{$1$-type.} The block-diagonal alternating cover of \cite[Theorems 3.4 and 4.3]{delcroix} gives the required faithful actions. Fix a finite nonregular subgroup $F$ of $G$. By Theorem~3.4(d), the family $\mathcal B_F$ is a Kegel cover. Choose an involution $x$ in $G$ (it exists by taking an involution in a Sylow subgroup of a finite stage with even quotient). For any $s$, Lemma~3.1 of \cite{meiernon} allows a stage $(H,\Omega)$ of $\mathcal B_F$ containing $x$ faithfully, with $x$ moving at least $2s$ letters. More precisely, Lemma~3.1 asserts that the subfamily of $\mathcal B_F$ satisfying this degree bound is itself a Kegel cover.

Choose a second pair $(L,\Lambda)$ in $\mathcal B_F$ containing $H$ faithfully. Theorem~3.4(c)
states that $H$ is $\Omega$-block-diagonal on $\Lambda$. Thus Theorem~4.3 applies to $(H,\Omega)$,
not merely to an abstract alternating quotient. Put $M=C_H(\Omega)$ and let $R$ be its minimal
normal supplement.

The transporter map in the proof of that theorem identifies $R$ with $(B\wr_\Omega\Alt(\Omega))'$,
where $B=(R\cap H_\omega)/R_\omega$. Here $H_\omega$ is a point stabilizer and $R_\omega$ its
minimal normal supplement to $M$. This supplement lies in $R\cap H_\omega$: both $R\cap H_\omega$
and $R_\omega$ are normal supplements in $H_\omega$, and the commutator of two such supplements
still maps onto the perfect simple quotient $A_{|\Omega|-1}$. This also proves uniqueness of the
minimal supplement.

To handle an involution $x$ possibly outside $R$, put $D=H_\omega/R_\omega$. The subgroup $R_\omega$
is normal in $H_\omega$, and $B\lhd D$. Choosing $r_i\in R$ carrying $\omega$ to $i$ gives the
standard homomorphism
\[H\longrightarrow D\wr_\Omega\Alt(\Omega),\qquad
h\longmapsto ((r_i^{-1}h r_{h^{-1}i}R_\omega)_i,\pi(h)),\]
with the usual left-action convention. The restriction to $R$ is the embedding above.

All coordinate labels of $x$ have the same class in $D/B$, since the transporters lie in $R$. On
each $2$-cycle their product is one. Conjugation by $B^\Omega$ makes all these pairs of labels equal
to a fixed pair $(d,d^{-1})$. Explicitly, on a two-cycle $(i,j)$ write the two labels as $a,a^{-1}$
and choose $d$ in their common prescribed coset for the first coordinate. With the convention that
conjugating by a base element $(b_i)$ replaces the first label by $b_i a b_j^{-1}$, set $b_i=d
a^{-1}\in B$, $b_j=1$. The second label becomes $d^{-1}$. Choose one orientation for each two-cycle
and use the same $d$ on all of them. Thus the pure even permutations of the pairs preserving their
chosen orientations commute with the conjugated image of $x$, and belong to the derived wreath
subgroup.

Conjugating back by the base preserves that subgroup. Since the map is injective on $R$, the
corresponding alternating subgroup of $R$ centralizes $x$ (its commutator with $x$ lies in $R$). The
degree bound above makes their orders unbounded. Lemma~\ref{bounds} excludes virtual solubility of
this fixed centralizer.

The finitary, $p$-type and $1$-type cases give a fixed centralizer with alternating sections of
unbounded order. The infinity-type case gives a fixed centralizer with finite $2$-subgroups of
unbounded derived length, unless it already has alternating sections of unbounded order.
Lemma~\ref{bounds} excludes virtual solubility in every case.
\end{proof}

\section{Conjugacy coverings: the reduction}\label{sec:second}
We turn to Problem 18.54. The obstruction for locally finite groups and the special cases discussed
in the introduction suggest looking for an infinite periodic group that is not locally finite. The
next theorem gives such a group.

\begin{theorem}[Problem 18.54]\label{thm:main}
For infinitely many primes $q$ there is a countably infinite simple group $G$ with a proper subgroup
$H\cong\PSL_2(q)$ such that
\[
  G=\bigcup_{g\in G}gHg^{-1}.
\]
\end{theorem}

The construction starts with a free product and successively conjugates elements into $H$ using
periodic HNN extensions. We must keep one finite subgroup outside $H$ and use a single filling
exponent at every stage. Once these two requirements are met, simplicity and infinitude follow from
the elementary observation below (compare \cite[Lemma~1]{cutolo}).

\begin{proposition}\label{prop:coverbasic}
If a group $G$ is covered by the conjugates of a proper finite nonabelian simple subgroup $H$, then
$G$ is infinite and simple and has the same set of element orders as $H$.
\end{proposition}
\begin{proof}
Conjugation preserves element orders, and $H$ is a subgroup of $G$. Thus the sets of element orders
coincide. Let $M$ be a nontrivial normal subgroup of $G$. Any nonidentity element of $M$ is
conjugate to a nonidentity element of $H$, so $M\cap H$ is a nontrivial normal subgroup of $H$.
Simplicity gives $H\le M$; normality then gives $gHg^{-1}\le M$ for every $g\in G$. The covering
property yields $M=G$.

If $G$ were finite, the number of conjugates of $H$ would be at most $[G:H]$. They all contain the
identity, so their union would have cardinality at most
\[
  1+[G:H](|H|-1)=|G|-[G:H]+1<|G|,
\]
contrary to the covering hypothesis.
\end{proof}

\section{Filling parameters and chain conditions}\label{sec:parameters}
The exponent must be large enough for Coulon's Proposition~5.1 and must divide the order of a cyclic
torus of $H$. In addition, the finite subgroups created by the fillings must be controlled so that
the next HNN extension satisfies the same hypotheses. We choose the numerical parameters and the
finite-group models before constructing any quotient.

Write \(D_s\) for the dihedral group of order \(2s\). Let \(\modelfamily\) be
the family of finite groups of exponent dividing \(12\) whose Sylow
\(2\)-subgroups embed in finite direct products of dihedral
\(2\)-groups. Its exponent is \(\mu=12\). Every \(2\)-subgroup of a
member of \(\modelfamily\) embeds in a power of \(D_N\) for any power
\(N\ge4\) of \(2\). Indeed, its images in the dihedral factors have
exponent at most \(4\). The family \(\modelfamily\) is closed under finite
direct products.

Fix $m=20$ and put $\nu_0=m+1$. Let $\delta_1,C_0,C_1,N_0$ be the constants in Coulon's
Proposition~5.1 \cite{coulon} for this value of $\nu_0$. Choose an edge length $\ell>0$ and a
hyperbolicity parameter $\delta>0$ satisfying
\[
  4\ell\le (\nu_0+5)C_0,\qquad
  \delta\le\delta_1,\qquad 420\delta<\ell/2.
\]
Next take an integer $N_1\ge N_0$ sufficiently large that
\[
  \frac{1}{C_0\sqrt{N_1}}\le\ell,
  \qquad \frac{C_1}{\sqrt{N_1}}<1.
\]
Choose a power $N$ of two with $3N\ge N_1$ and set $n=3N$. The second inequality makes the length
contraction strict; the other inequalities will be used to verify the geometric hypotheses on the
Bass--Serre trees. For definiteness require
\(2^{m+3\mu+4}\mid N\); this is stronger than needed for the following
divisibility conditions. Coulon's Lemma~3.16 requires
\(2^{r+3}\mu\mid n\), where \(r\) is the reflection rank. For a chain
of length \(k\), the proof of Lemma~4.65 bounds this rank by \(k-1\),
so its hypothesis \(2^{k+2}\mu\mid n\) suffices. Our choice ensures
this condition for \(k\le m+1\), as well as
\(2^{\nu_0+2}\mu\mid n\) and \(\mu\mid n/2\) in
\cite[Proposition~5.1]{coulon}.

Choose a prime \(q>5\) such that
\[
q\equiv 1+2n\pmod{12n},\qquad q\equiv2\pmod5.
\]
The moduli $12n$ and $5$ are coprime. The residue $1+2n$ is coprime to $12n$ because $n=3N$ with $N$
a power of two; the residue $2$ is coprime to $5$. The Chinese remainder theorem therefore gives a
reduced residue class modulo $60n$, and Dirichlet's theorem gives infinitely many primes in that
class. Put \(H=\PSL_2(q)\) and \(U=C_2^3\).
The split torus of \(H\) is cyclic of order \(a=(q-1)/2\), a multiple
of \(n\) with \(2\)-part \(N\) and \(3\)-part \(3\). The nonsplit
torus has order \((q+1)/2\) coprime to \(6\). A Sylow \(2\)-subgroup
of \(H\) is \(D_N\). Let \(\mathcal F\) be the class of finite
groups that embed in one of
\begin{equation}\label{eq:models}
H,\qquad U,\qquad D_n\times D_N^r\times E
\quad (r\ge0,\ E\in\modelfamily).
\end{equation}
Every \(2\)-subgroup of a member of this class embeds in a power
of \(D_N\).

A chain is a tuple \(g_0,\dots,g_m\) with \(g_i=h^ig_0h^{-i}\).
We impose two conditions on chains of this fixed length. The first is algebraic; the second depends
on the hyperbolic action.
\begin{itemize}
\item[(F)] If \(\gen{g_0,\dots,g_m}\) is finite, then
\begin{equation}\label{eq:interior}
\gen{g_1,\dots,g_{m-2}}=\gen{g_2,\dots,g_{m-1}}.
\end{equation}
\item[(L)] For a specified hyperbolic action, if \(\gen{g_0,\dots,g_m}\)
is a loxodromic subgroup, then \(\gen{g_0,h}\) is a loxodromic subgroup.
\end{itemize}
A loxodromic subgroup here is an elementary subgroup containing a
loxodromic element, in Coulon's terminology.
The two groups in \eqref{eq:interior} are conjugate by $h$. If they are equal, their common value is
normalized by $h$ and contains all translates of each of its generators. It therefore equals
$\gen{g_0,\dots,g_m}$. This explains why (F) is useful even though its formulation omits the
endpoints.
If \(g_0,h\) lie in a dihedral pair of type \((\modelfamily,N)\),
\cite[Proposition~3.15]{coulon} gives~\eqref{eq:interior} in both
directions on \(g_1,\dots,g_{m-1}\), since \(m-2\ge\mu+2\).
The same calculation works in a cone stabilizer embedded as in the
last term of~\eqref{eq:models}, since it takes place in the dihedral
factors and the exponent-\(\mu\) factor.

\begin{lemma}[Algebraic chain identity]\label{lem:chainidentity}
Suppose that $J$ embeds in a direct product of dihedral groups and groups of exponent dividing $12$.
For $g_i=h^ig_0h^{-i}$ in $J$, one has
\begin{equation}\label{eq:chainidentity}
  g_{i+14}=g_{i+12}g_i^{-1}g_{i+2}.
\end{equation}
In particular, for $m\ge16$ the two interior subgroups in \eqref{eq:interior} coincide, without a
finiteness hypothesis on the subgroup generated by the chain.
\end{lemma}
\begin{proof}
It suffices to check each coordinate. In a group of exponent dividing $12$, conjugation by $h^{12}$
is the identity. In a dihedral group write $g_i=r^{a_i}s^e$, $h=r^bs^f$, where $srs=r^{-1}$ and
$e,f\in\{0,1\}$. Conjugation yields $a_{i+1}=(-1)^f a_i+(1-(-1)^e)b$. Thus either $a_{i+2}=a_i$, or
the successive two-step differences are constant. In both cases $a_{i+14}=a_{i+12}-a_i+a_{i+2}$.
Multiplication in the dihedral group gives precisely the displayed identity.

For $m\ge16$, apply the identity with $i=m-15$ to express $g_{m-1}$ in the first interior subgroup;
apply it with $i=1$ and rearrange to express $g_1$ in the second. Hence the two subgroups coincide.
\end{proof}

\begin{lemma}[Lifting ordinary chains at a cone apex]\label{lem:ordinarylift}
Consider a filling step under the hypotheses of Coulon's Proposition~5.1 with the parameters fixed
above. Suppose that $\bar F=\gen{\bar g_0,\ldots,\bar g_m}$ is a finite chain group in a cone
stabilizer $\Stab(\bar v)$ which does not lift isomorphically as an elliptic subgroup, and its
conjugator $\bar h$ moves $\bar v$. Then the chain has a lift to an ordinary chain contained in the
corresponding cylinder stabilizer, and this lifted group is finite or loxodromic. The lifted
conjugator is not required to be a lift of $\bar h$.
\end{lemma}
\begin{proof}
Write $\bar F_v=\ker q_{\bar v}$ for the kernel of the geometric dihedral realization. The two
consecutive subgroups $\gen{\bar g_0,\ldots,\bar g_{m-1}}$ and $\gen{\bar g_1,\ldots,\bar g_m}$ fix
$\bar v$ and respectively $\bar h^{-1}\bar v$ and $\bar h\bar v$. A strict rotation at a cone apex fixes no other cone apex, by \cite[Proposition~4.16]{coulon}.
Thus neither subgroup contains a strict rotation at $\bar v$, and their images in the geometric dihedral quotient have order at most two and are trivial
or generated by a reflection. Their images must be distinct nontrivial reflection subgroups;
otherwise $\bar F$ itself would lie in a reflection group and lift by
\cite[Proposition~4.33]{coulon}. Put $\bar C=\bar F\cap\bar F_v$. All interior terms lie in $\bar
C$. The groups $\bar A=\gen{\bar g_0,\bar C}$ and $\bar B=\gen{\bar g_m,\bar C}$ lie in the two
reflection groups. By \cite[Corollary~4.34]{coulon} they have isomorphic elliptic lifts $A,B$ in the
same cylinder stabilizer $J=\Stab(Y)$. The exact sequence there identifies the elliptic kernel $F_J$
of $J$ isomorphically with $\bar F_v$. The preimages of $\bar C$ in $A,B$ are both contained in
$F_J$: their projections to the infinite dihedral or cyclic quotient of $J$ are finite, and the
natural reduction to $D_n$ is injective on finite subgroups of that quotient. Hence the two lifts
agree on $\bar C$. In particular the lifts $a_0,\ldots,a_{m-1}$ in $A$ and $b_1,\ldots,b_m$ in $B$
agree at the interior indices. Proposition~4.30 of \cite{coulon}, applied to the two consecutive
lists and the quotient conjugation, supplies a conjugator $h_0$ between these lifted lists. The
chain $(a_0,\ldots,a_{m-1},b_m)$ lies in $J$. The type condition makes $J$
finite-by-virtually-cyclic, with elliptic subgroups finite, so the lifted group is finite or
loxodromic. This is the lifting mechanism of \cite[Lemma~4.64]{coulon}; the additional strong-chain
hypothesis there concerns the nature of the lifted prefix, not this ordinary-chain construction.
\end{proof}

\begin{lemma}[Preservation of chain conditions under filling]\label{lem:fill}
Consider a step of Coulon's Proposition~5.1 with the parameters above.
Suppose the source satisfies (F) and (L), all its elliptic subgroups
are periodic, and it has no finitely generated parabolic subgroup.
These properties hold after the step.
\end{lemma}

\begin{proof}
If the set of filling elements is empty, the group is unchanged
and its metric is rescaled, so the assertions are immediate.
Otherwise we use the small-cancellation construction in the proof of
\cite[Proposition~5.1]{coulon}. The assertions about elliptic and
parabolic subgroups follow from that proposition. The type condition on dihedral pairs
holds before and after the step. It implies that the elliptic
kernel of every loxodromic subgroup embeds in \(D_N^r\times E\)
for some \(E\in\modelfamily\), so this kernel is finite.
An elliptic subgroup of a loxodromic subgroup is finite and is a
dihedral germ, since a power of a loxodromic element centralizes the
kernel and the image of the elliptic subgroup has order at most \(2\).

For completeness, the inheritance of dihedral germs by subgroups
used in \cite[Lemma~4.65]{coulon} follows here by Sylow conjugacy.
A germ \(S\) has a subgroup \(S_0\) of \(2\)-power index normalized
by a loxodromic element. Then \(S_0\) lies in a finite loxodromic
kernel, so \(S\) is finite with prime divisors only \(2,3\).
For \(W\le S\), a Sylow \(3\)-subgroup of \(W\) is conjugate in \(S\)
into \(S_0\). A power of a suitable conjugate of the loxodromic element
centralizes that Sylow subgroup. Thus \(W\) is a germ.

For (F), let \(\bar F=\gen{\bar g_0,\dots,\bar g_m}\) be finite in the
quotient. If it lifts isomorphically to an elliptic subgroup,
\cite[Proposition~4.30]{coulon} lifts the conjugation between its
two consecutive lists, and (F) applies to the lifted chain.
Otherwise \(\bar F\) lies in the stabilizer of a cone apex \(v\)
by \cite[Proposition~4.33]{coulon}. If \(\bar h\) fixes \(v\),
use the cone-stabilizer calculation following~\eqref{eq:interior}.

If $\bar h$ moves $v$, Lemma~\ref{lem:ordinarylift} produces a chain in the cylinder stabilizer. For
a finite lifted chain group use (F), and for a loxodromic lifted chain group use (L) and
Proposition~3.15 (or the algebraic identity of Lemma~\ref{lem:chainidentity} in its dihedral type
embedding). In either case~\eqref{eq:interior} passes to the quotient. Notice that an isomorphic
lift of the entire nonliftable finite group is neither asserted nor needed.

For (L), let \(\bar F=\gen{\bar g_0,\dots,\bar g_m}\) be loxodromic.
If the initial \(m\) terms generate a loxodromic subgroup, a
loxodromic element in it and its \(\bar h\)-conjugate have the
same pair of boundary points. Consequently \(\bar h\) preserves the
pair and the conclusion holds. Otherwise the initial subgroup is
elliptic in \(\bar F\), hence a germ. Apply
\cite[Lemma~4.65]{coulon}. It gives either the desired conclusion or a modified strong chain that admits a lift and agrees with the original on the interior terms after projection.

The distinction between $m$ and $\nu_0=m+1$ matters: the strong $\nu$-invariant alone does not
control chains of length $m$. We instead record a feature of the construction in the proof of
\cite[Lemma~4.65]{coulon}. It yields a modified chain with unchanged interior terms for which
one of the following holds: the modified chain group is finite in the quotient, or the modified
chain lifts to an elementary group that is virtually cyclic. Here is why the stronger description
of the lift is available.

Let $\bar C$ be the finite elliptic kernel of the original loxodromic chain group, and let
$\bar A=\gen{\bar g_0,\bar C}$ and $\bar B=\gen{\bar g_m,\bar C}$. Both contain $\bar C$ with
index two. In Case~1 of Coulon's proof, both groups lift. Proposition~4.46 and the subsequent
list-lifting construction place the lifted chain in $\gen{A,uBu^{-1}}$, where the lifts share the
same finite normal subgroup mapping isomorphically to $\bar C$. The quotient by this subgroup is
a quotient of $C_2*C_2$, hence virtually cyclic. The ambient group of the lifted chain is therefore
virtually cyclic. Only the last term of the chain is modified in this case.

In Case~2, the endpoint modification leaves every interior term unchanged and produces groups
$\bar A',\bar B'$ containing $\bar C$ with index at most two, with $\bar A'$ liftable. Their generated
group is virtually cyclic, again because its quotient by $\bar C$ is a quotient of $C_2*C_2$. The group is elementary by Coulon's construction. If
this group is elliptic (Case~2.A), it is periodic and virtually cyclic, and hence finite. If it is
loxodromic (Case~2.B) and $\bar B'$ lifts, the construction returns to Case~1. Otherwise Coulon
reverses the chain and performs a second endpoint modification; in this branch both new reflection
groups lift. The resulting elementary group is either elliptic and finite as above or loxodromic
and treated by Case~1. The endpoint modifications are justified by the divisibility condition
for Lemma~3.16, verified in Section~\ref{sec:parameters}. Reversal merely interchanges the two
sides of~\eqref{eq:interior}.

In the finite-quotient alternative we can apply (F) directly in the quotient, since its preservation
has already been proved. In the lifted alternative let $a_0,\ldots,a_m$ be the lifted chain. Its
generated group is virtually cyclic and elementary; if elliptic it is finite by periodicity,
and otherwise it is loxodromic, since there are no finitely generated parabolic subgroups. Apply
(F) in the finite case, or (L) followed by Proposition~3.15 in the loxodromic case. We obtain
\[
  \gen{a_1,\ldots,a_{m-2}}=\gen{a_2,\ldots,a_{m-1}}.
\]
Projecting gives~\eqref{eq:interior} in the original chain, since no interior term has changed.
Thus either alternative gives the desired interior equality. The common subgroup is normalized
by $\bar h$ and equals $\bar F$. Its pair of boundary points is preserved by $\bar h$ and by
$\bar g_0$; the group $\gen{\bar g_0,\bar h}$ contains $\bar F$ and is therefore loxodromic. This
proves (L).
\end{proof}

\section{The initial tree actions}\label{sec:trees}
The previous section shows how the chain conditions survive a filling. To apply this result
repeatedly, we must establish the same conditions at the beginning of each new tree action and bound
the other invariants in Coulon's Proposition~5.1 independently of the vertex group.

We use the Bass--Serre tree of \(H*U\) and the tree of an HNN
extension of a periodic group \(V\) along an isomorphism between
cyclic subgroups \(A,B\le V\) of common order \(d\mid n\).
In the HNN case assume \(H\le V\), assume (F) for \(V\), and assume
all finite subgroups of \(V\) belong to \(\mathcal F\).

\paragraph{Finite chains in \(H\) and \(U\).}
Property (F) follows from $|U|=8$ in $U$. To see why short chains suffice in $H$, put
$L_j=\gen{g_1,\ldots,g_j}$ for $j\ge1$. If $L_j=L_{j+1}$, then $hL_jh^{-1}\le L_j$;
finiteness makes this an equality. Hence all terms of the chain belong to $L_j$, including $g_0$,
and every subsequent prefix is equal to $L_j$. Until stabilization, all inclusions are strict. By Dickson's
classification, every proper subgroup is contained in a torus
normalizer or a Borel subgroup, or is isomorphic to \(A_4\) or
\(S_4\). The hypotheses on \(q\) exclude subfield groups and \(A_5\)
\cite[Theorem~A.1]{dickson}. In a torus normalizer, elements of order
greater than two belong to the torus. If consecutive involutions
fail to commute, they are all reflections. Their consecutive
products have the same order and hence generate the same subgroup
of the cyclic torus, so the first two involutions generate all the
terms under consideration.

For commuting consecutive involutions, a repeated term already forces a prefix equality.
In a sequence of distinct terms, each consecutive block of noncentral reflections has length at
most two: a noncentral reflection has at most one other commuting reflection. The unique central
involution, if present, separates at most two such blocks. Thus there are at most five distinct
terms before stabilization.

In a Borel subgroup \(C_q\rtimes C_a\), all order-\(q\)
elements lie in \(C_q\). For orders coprime to \(q\), the images of
all prefixes in \(C_a\) coincide, and their intersections with
\(C_q\) can increase only once. Finally, \(A_4\) and \(S_4\) have
order at most \(24\). These bounds apply to every prefix generating a proper subgroup: in a torus normalizer
there are at most five strict nontrivial prefix steps, in a Borel subgroup at most two, and in
$A_4$ or $S_4$ at most $\lfloor\log_2 24\rfloor=4$. If a prefix first generates $H$, at most one
additional strict step is needed. Consequently $L_j$ stabilizes well before $j=m-2=18$.
The stabilized subgroup is normalized by $h$, so it equals its conjugate, proving (F) in $H$.

\paragraph{Chains and geometry on the trees.}
If a finite chain group fixes a vertex \(v\) and \(hv=v\), (F)
follows from (F) in the vertex group. If \(hv\ne v\), then \(g_0,g_1\)
lie in the cyclic stabilizer of an edge from \(v\) to \(h^{-1}v\).
They have equal order and generate the same subgroup, normalized
by \(h\). This proves (F).

For (L), a loxodromic element in the
initial \(m\) terms and its conjugate have the same axis. If the
initial \(m\) terms instead fix a vertex \(v\), the whole chain
fixes \(v\) when \(hv=v\). When \(hv\ne v\), the interior terms
\(g_1,g_2\) lie in a cyclic edge stabilizer between \(v\) and
\(hv\). They generate the same subgroup, normalized by \(h\),
again forcing the whole chain to be elliptic. This proves (L).

We next verify the bound on the strong $\nu$-invariant. Take a chain $g_0,\ldots,g_{m+1}$ that generates an elementary subgroup, with conjugator $h$, as in \cite[Definition~3.12]{coulon}.

If $h$ is loxodromic, consider $E_0=\gen{g_0,g_1,g_2}$. If $E_0$ fixes a vertex, the edge argument above shows that $g_0,g_1$ generate the same cyclic subgroup, normalized by $h$. If $E_0$ does not fix a vertex, it contains a loxodromic element: a finitely generated subgroup acting on a tree without inversions either fixes a vertex or contains such an element. This element and its $h$-conjugate belong to the elementary chain group, so $h$ preserves their common axis. In either case $\gen{g_0,h}$ is loxodromic and has dihedral shape by \cite[Lemma~3.11]{coulon}.

If $h$ is elliptic, the definition requires the first $m+1$ terms to lie in a dihedral germ. A germ is finite here, since its subgroup of index a power of two lies in a finite axis kernel. Its order has no odd prime divisor other than three because the edge stabilizers have orders dividing $n$. The Sylow argument in Lemma~\ref{lem:fill} shows that subgroups of a germ are germs. Apply (F) to the finite subgroup $\gen{g_0,\ldots,g_m}$. This subgroup is normalized by $h$, so $\gen{g_0,h}$ is a cyclic extension of a germ and has dihedral shape.

Thus $\nu_{\rm stg}\le m+1=\nu_0$. The distinction between $m$ and $m+1$ matters: in the elliptic-conjugator case only the initial terms, not necessarily the entire chain group, are known to lie in a finite germ.

Both trees have non-elementary gentle actions. For gentleness the
kernel of an axis action lies in a finite edge stabilizer, and the
orientation-preserving image on the axis is infinite cyclic; the
extension therefore splits.

Neither tree admits a finitely generated
parabolic subgroup: if a finitely generated subgroup contains no
loxodromic element, the fixed subtrees of its generators intersect
pairwise (otherwise a product is loxodromic), and the finite Helly
property for subtrees gives a common fixed vertex. For
non-elementarity the free product has factors of orders greater
than two, and in the HNN case the two edge indices exceed two as
\(|H|>2n\). Give every edge a fixed length \(\ell>0\). The injectivity
radius is at least \(\ell\). For \(420\delta<\ell/2\), the parameter
\(A(G,T,420\delta)\) is at most \(4\ell\). Indeed, if two points more
than \(4\ell\) apart are moved by less than \(\ell/2\), any middle
vertex in their joining segment moves by less than \(\ell/2\) in the
common portion of the segment and its image, so is fixed.

The choices of $\ell,\delta,N_1,N$ made before selecting $q$ now give exactly the required bounds
$A(G,T,420\delta)\le(\nu_0+5)C_0$, $\operatorname{inj}(G,T)\ge 1/(C_0\sqrt{N_1})$, and
$\max\{\nu_{\rm stg},\mu+4\}\le\nu_0$. The filling contraction factor $C_1/\sqrt{N_1}$ is strictly
less than one and independent of the chosen HNN extension.

\paragraph{Elliptic dihedral pairs.}
For a dihedral pair \((J,C)\), the type condition asks for
homomorphisms to \(D_N^r\) and \(E\in\modelfamily\) which together are
injective on \(C\) \cite[Definition~3.14]{coulon}. If \(J\) is
elliptic, then \(C\) is finite as a germ, and \(J/C\) is a periodic
subgroup of a dihedral group, hence finite. For \(J\le U\) or \(J\)
inside a cone model in~\eqref{eq:models}, use
\(D_n\hookrightarrow D_N\times D_3\) and \(D_3\in\modelfamily\).
For \(J\le H\), consider the subgroup list above. In a torus
normalizer, quotient out the part of the torus of order coprime
to \(6\). The quotient embeds in \(D_N\times D_3\) and the
projection is injective on \(C\).

In a Borel subgroup containing
\(C_q\), the normal group \(C\) intersects \(C_q\) trivially and
therefore centralizes it. Since \(C_H(C_q)=C_q\), we have \(C=1\).
A Borel subgroup avoiding \(C_q\) is cyclic and is treated as a
torus subgroup. The subgroups \(A_4,S_4\) are in \(\modelfamily\).
For \(J=H\), simplicity gives \(C=1\).

\paragraph{Loxodromic dihedral pairs.}
For a loxodromic dihedral pair $(J,C)$ the germ $C$ is finite, and as a finite normal subgroup it
fixes the axis pointwise. Conversely the pointwise axis kernel is finite (it lies in a finite edge
stabilizer) and normal in $J$. Its image in $J/C$, an infinite subgroup of a dihedral group, is
finite normal and hence trivial, since the nonzero translations have unbounded conjugacy orbits on
reflections. Therefore $C$ is precisely the axis kernel. The axis kernel in \(H*U\) is trivial.

In the HNN tree it is cyclic
of order dividing \(d\), and \(J/C\) is \(\mathbb Z\) or \(D_\infty\).
We choose the isomorphism \(A\to B\). If \(z\in V\) normalizes a
cyclic \(2\)-subgroup, together they generate a finite group because
\(z\) has finite order. The odd part of \(z\) acts trivially, and the
\(2\)-part acts by identity or inversion. Indeed, the \(2\)-group
generated by that part and the cyclic group embeds in a power of
\(D_N\). Some coordinate preserves the order of the cyclic
generator, and in that coordinate conjugation has the claimed form.

Write $A_i,B_i$ for the unique subgroups of order $2^i$ in the attaching groups, for $0\le i\le
v_2(d)$. Choose the largest $i_0$ for which $A_{i_0}$ and $B_{i_0}$ are conjugate in $V$, allowing
$i_0=0$. Choose one such conjugation. It extends to an isomorphism $\alpha:A\to B$: restriction of
automorphisms of a cyclic $2$-group to its subgroups is surjective, and the odd part can be chosen
independently. Fix a generator of $A$ and its image under $\alpha$ as compatible coordinates on the
two ends of the edge. For $i\le i_0$, every conjugation from $A_i$ to $B_i$ differs from this
restriction of $\alpha$ by an automorphism induced by the normalizer of $A_i$ or $B_i$, hence by a
sign. For $i>i_0$ no such conjugation exists. More explicitly, for $i\le i_0$ and a conjugation
$\gamma:A_i\to B_i$ induced by an element of $V$, the comparison diagram is
\[
\begin{array}{ccc}
 A_i & \xrightarrow{\ \alpha|_{A_i}\ } & B_i\\[-1pt]
 \big\downarrow{\scriptstyle \gamma} & & \big\downarrow{\scriptstyle\mathrm{id}}\\[-1pt]
 B_i & \xrightarrow{\ z\mapsto z^{\varepsilon}\ } & B_i,
\end{array}
\qquad \varepsilon\in\{1,-1\}.
\]
Indeed, $\alpha|_{A_i}\gamma^{-1}$ is induced by a normalizer of $B_i$. The diagram expresses
precisely the agreement of the two coordinates up to inversion.

Each edge of the Bass--Serre tree is a translate of the original oriented edge; transport the cyclic
coordinate of its stabilizer by that translate. The coordinate is independent of the chosen
translating element, because the stabilizer of the edge centralizes itself. Let $C_{(2)}$ denote the
$2$-part of the axis kernel, of order $2^i$. For consecutive edges on the axis, conjugate their
common vertex to the reference vertex. The embeddings of $C_{(2)}$ in the two edge stabilizers
identify it with conjugates in $V$ of either $A_i$ or $B_i$. If these types coincide, comparison is
by a normalizer; if they differ, it is by a conjugation between $A_i$ and $B_i$. In the second case
necessarily $i\le i_0$. Thus the two restrictions of the cyclic coordinates to $C_{(2)}$ differ only
by a sign. The same holds for any two edges of the axis, by taking the finite segment between them.
The transported coordinates are equivariant under $J$ (the ambient group preserves the orientation
of the edges as edges of the HNN tree, even when an element reverses the axis).

Comparing the coordinate of an edge and its image under $j\in J$ now proves that conjugation by $j$
on $C_{(2)}$ is the identity or inversion.

First kill the odd part of \(C\), and map the remaining generator
\(c\), of order \(2^j\), to a rotation of that order in \(D_N\).
If \(J/C\) is cyclic, map a lift of the generator to the identity
or a reflection according to its action on \(c\). If \(J/C\) is
infinite dihedral, take lifts \(s_1,s_2\) of its two free reflection
generators. Each lift fixes a vertex on the axis because the tree
action has no edge inversions. For each lift we must preserve its
action on \(c\) and its square in \(\gen c\). If it acts by
nontrivial inversion, a nontrivial square would be the central
involution of \(\gen c\). The lift and the element of order four
in \(\gen c\) would then generate \(Q_8\). The group generated by
the lift and the kernel before killing the odd part is finite
and fixes a vertex. Its Sylow \(2\)-subgroup embeds in a power of
\(D_N\) and maps isomorphically to the quotient by its odd kernel.
This excludes \(Q_8\), since every homomorphism from \(Q_8\) to a
dihedral \(2\)-group kills its central involution. Thus the square
is trivial and the lift can map to a reflection.

If it centralizes
\(c\), map it to a rotation with the correct square. A square root
exists when \(2^j<N\). For \(2^j=N\), the square is an even power of
\(c\), since no element of the vertex group has order \(2N\). These
assignments give a homomorphism to \(D_N\) injective on the
\(2\)-part of \(C\). In the dihedral case this follows from the
presentation as the amalgam of the two preimages of the order-two
factors over \(\gen c\).

Next kill the \(2\)-part of \(C\), leaving a kernel of order at
most \(3\). For a lift \(u\) of a generator of the translation
group, \(\gen{u^6}\) is normal and has trivial intersection with
the kernel. The action on the kernel has order at most two,
and a lift of a reflection conjugates \(u\) to \(c_0u^{-1}\),
where \((c_0u^{-1})^6=u^{-6}\).

The quotient by \(\gen{u^6}\) is
finite of exponent dividing \(6\). Its Sylow \(2\)-subgroup
embeds in a dihedral group via projection modulo its odd kernel.
This quotient is in \(\modelfamily\), and the map is injective on the
odd part of \(C\). The two maps give the desired type
\((\modelfamily,N)\).

\section{Uniform periodic extensions}\label{sec:restart}
We can now perform all the fillings with the parameters fixed in Section~\ref{sec:parameters}. The
next lemma packages the conclusion in the form needed for the increasing union. Its output preserves
the hypotheses for its next application.

\begin{lemma}[Uniform periodic extension]\label{lem:restart}
The group \(H*U\) has a periodic quotient \(Q_0\) in which both
factors embed. If \(V\) is a countable periodic group containing
\(H\), satisfying (F), and having all finite subgroups in
\(\mathcal F\), then for every \(x\in V\) of order \(d\mid n\)
there is a countable periodic group \(Q\) containing \(V\) in
which \(x\) is conjugate to an element of \(H\).
Both \(Q_0\) and \(Q\) satisfy (F) and have all finite subgroups in
\(\mathcal F\). Every element whose order does not divide \(n\)
is conjugate into a surviving vertex group. The integer \(n\)
is the same in all applications.
\end{lemma}

\begin{proof}
In the HNN case take \(A=\gen{x}\) and take \(B\) of order \(d\)
in the split torus of \(H\), with the isomorphism chosen above.
The tree verifications in Section~\ref{sec:trees} give the hypotheses of
\cite[Proposition~5.1]{coulon}. Iterate that proposition, using its fixed constants and the same
exponent $n$. At every finite stage retain its geometric bounds, the type condition on dihedral
pairs, the periodicity of elliptic subgroups, and the absence of finitely generated parabolic
subgroups. Lemma~\ref{lem:fill} preserves (F) and (L). The proposition also embeds each original
vertex group at every step, because those groups are elliptic and remain so.

Write $\tau_j(g_j)$ for the stable translation length of the image $g_j$ of an element at the $j$th
stage. Put $\lambda=C_1/\sqrt{N_1}<1$. The proposition gives
\[
  \tau_j(g_j)\leq\lambda^j\tau_0(g_0).
\]
Every loxodromic element at any stage has stable translation length at least $1/(C_0\sqrt{N_1})$.
The two estimates show that $g_j$ cannot remain loxodromic for all $j$. It becomes elliptic at a
finite stage, since there are no parabolic cyclic subgroups.
By \cite[Proposition~4.33 and Lemma~4.56]{coulon}, every elliptic
subgroup either lifts isomorphically as an elliptic subgroup or lies
in a cone stabilizer as in \eqref{eq:models}, of exponent dividing
\(n\).

Tracing an element
back proves periodicity of the limit and the assertion about
orders not dividing \(n\).

A finite subgroup of the limit lifts isomorphically at a late
finite stage by lifting its finite multiplication table.
Tracing this subgroup back gives~\eqref{eq:models}. Lifting
that table together with the finitely many chain relations
also gives (F) in the limit. The group \(V\) embeds throughout
and the HNN conjugation remains valid in the limit.
\end{proof}

\begin{proof}[Proof of Theorem~\ref{thm:main}]
Let $Q_0$ be the periodic quotient of $H*U$ in Lemma~\ref{lem:restart}. Both factors embed, and
every element of order not dividing $n$ is conjugate into $H$, because the other factor $U$ has
exponent two.

Construct an increasing sequence of countable periodic groups
\[
  Q_0\le Q_1\le Q_2\le\cdots.
\]
At stage $i$, maintain (F), membership of every finite subgroup in $\mathcal F$, and the assertion
that every element of order not dividing $n$ is conjugate into $H$. The first two conditions hold in
$Q_0$ by Lemma~\ref{lem:restart}. If the next chosen element is already conjugate into $H$, leave
the group unchanged. Otherwise its order divides $n$, so the extension lemma gives $Q_{i+1}$
containing $Q_i$ in which this element is conjugate into $H$. The lemma preserves (F) and the
finite-subgroup condition. Every element of order not dividing $n$ in $Q_{i+1}$ is conjugate into
$Q_i$, so the third condition is preserved as well.

For precision, choose a surjective sequence indexed by the nonnegative integers for each $Q_i$
as soon as it is constructed, allowing repetitions if the group is finite. Process the pairs $(i,j)$ of
nonnegative integers in order of increasing $i+j$, breaking ties by increasing $i$. At the stage
corresponding to $(i,j)$, use the $j$th element of $Q_i$ as the chosen element. This stage is at
least $i$, so the enumeration is already available. Every element of every $Q_i$ is eventually
processed. Hence, in the countable union $G=\bigcup_i Q_i$, every element is conjugate into $H$.

The embedded subgroup $U\cong C_2^3$ is not contained in $H$, because a dihedral Sylow $2$-subgroup
has elementary abelian rank at most two. Thus $H<G$. Proposition~\ref{prop:coverbasic} gives
simplicity and infinitude, completing the proof.
\end{proof}

\begin{corollary}
For each prime $q$ supplied by Theorem~\ref{thm:main}, the constructed group $G$ has the same set of
element orders, and the same exponent, as $\PSL_2(q)$. It is not locally finite.
\end{corollary}
\begin{proof}
The equality of element orders follows from Proposition~\ref{prop:coverbasic}; taking their least
common multiple gives equality of exponents. If $G$ were locally finite, \cite[Theorem~2]{cutolo}
would force $G=H$, contradicting the proper inclusion.
\end{proof}

\section*{Disclosure}
Generative AI tools were used in developing, checking and editing the mathematical arguments and in
preparing the manuscript. The results have not undergone external peer review, and no complete
formal proof certificate is claimed.


\begin{thebibliography}{99}
\bibitem{cherlin}
G. Cherlin, On the relational complexity of a finite permutation group, J. Algebraic Combin.
\textbf{43} (2016), 339--374.
\href{https://doi.org/10.1007/s10801-015-0636-8}{doi:10.1007/s10801-015-0636-8}.

\bibitem{coulon}
R. Coulon, Infinite periodic groups of even exponents, preprint, arXiv:1810.08372v5 (2026). All
numbered results from this work refer to version 5. \url{https://arxiv.org/abs/1810.08372v5}.

\bibitem{cutolo}
G. Cutolo, H. Smith and J. Wiegold, Groups covered by conjugates of proper subgroups, J. Algebra
\textbf{293} (2005), 261--268. \url{https://www.dma.unina.it/cutolo/papers/JAlg05.pdf}.

\bibitem{delcroix}
S. Delcroix and U. Meierfrankenfeld, \emph{Locally Finite Simple Groups of 1-Type}, J. Algebra
\textbf{247} (2002), 728--746.
\url{https://users.math.msu.edu/users/meierfra/Preprints/1type/1type.pdf}.

\bibitem{feitthompson}
W. Feit and J. G. Thompson, Solvability of groups of odd order, Pacific J. Math. \textbf{13} (1963), 775--1029.

\bibitem{halltype}
D. Gorenstein, \emph{Finite Groups}, Harper \& Row, 1968, Theorem 5.4.9 (the theorem of P. Hall on
groups of symplectic type).

\bibitem{dickson}
R. M. Guralnick and M. E. Zieve, \emph{Polynomials with
\(\mathrm{PSL}(2)\) monodromy}, Ann. of Math. \textbf{172}
(2010), 1315--1359. Appendix A.

\bibitem{hall}
J. I. Hall, Periodic simple groups of finitary linear transformations, Ann. of Math. \textbf{163}
(2006), 445--498.
\href{https://doi.org/10.4007/annals.2006.163.445}{doi:10.4007/annals.2006.163.445}.

\bibitem{jabara}
E. Jabara, A note on groups covered by conjugates of a proper subgroup, J. Algebra \textbf{370}
(2012), 171--175.
\href{https://doi.org/10.1016/j.jalgebra.2012.08.001}{doi:10.1016/j.jalgebra.2012.08.001}.

\bibitem{kourovka}
E. I. Khukhro and V. D. Mazurov (eds.), \emph{Unsolved Problems in Group Theory: The Kourovka
Notebook}, 21st ed., Problems 18.53 and 18.54, version 51, 30 November 2026.
\url{https://arxiv.org/abs/1401.0300v51}.

\bibitem{meiercentral}
U. Meierfrankenfeld, \emph{A non-linear locally finite simple group with a $p$-group as
centralizer}, Turkish J. Math. \textbf{31} (2007), 95--103.
\url{https://users.math.msu.edu/users/meierfra/Preprints/Antalya/antalya.pdf}.

\bibitem{meiernon}
U. Meierfrankenfeld, \emph{Non Finitary Locally Finite Simple Groups}, especially Theorem A and
Lemma 3.1. \url{https://users.math.msu.edu/users/meierfra/Preprints/Nflfsg/nflfsg.pdf}.
\end{thebibliography}
\end{document}